\documentclass[a4paper, 12pt]{amsart}
\usepackage[
  a4paper,
  left=29mm, right=29mm,
  top=26mm, bottom=26mm,
  headheight=16pt, headsep=16pt, footskip=28pt
]{geometry}
\usepackage{amsmath, amscd}
\usepackage{amssymb}
\usepackage{calligra}
\usepackage{mathrsfs}

\usepackage[T1]{fontenc}
\usepackage[no-math]{newpxtext}
\usepackage{microtype}
\usepackage{xcolor, fancyhdr, etoolbox}
\usepackage[colorlinks]{hyperref}

\definecolor{paperAccent}{HTML}{214F51}
\definecolor{paperMuted}{HTML}{536265}
\definecolor{paperRule}{HTML}{B8C6C4}
\hypersetup{linkcolor=paperAccent, citecolor=paperAccent, urlcolor=paperAccent}

\fancypagestyle{firstpage}{%
  \fancyhf{}%
  \fancyfoot[R]{\footnotesize\color{paperMuted}\thepage}%
}

\makeatletter
\pretocmd{\@maketitle}{%
  \hypersetup{pdftitle={\@title},pdfauthor={\authors}}%
}{}{}
\patchcmd{\@maketitle}{\global\topskip42\p@\relax}{}{}{}
\renewcommand{\@settitle}{%
 
  \begingroup
    \centering\bfseries\fontsize{20}{24}\selectfont
    \noindent\@title\par
  \endgroup
}
\patchcmd{\@setauthors}
  {\centering\footnotesize \@topsep30\p@}
  {\centering\large \@topsep25\p@}{}{}
\patchcmd{\@setauthors}{\MakeUppercase{\authors}}{\authors}{}{}
\patchcmd{\abstract}{\leftmargin3pc}{\leftmargin1.25em}{}{}
\patchcmd{\abstract}{\scshape\abstractname.}
  {\scshape\color{paperAccent}\abstractname}{}{}
\patchcmd{\@adminfootnotes}{\@footnotetext{\@setsubjclass}}{}{}{}
\patchcmd{\@adminfootnotes}{\@footnotetext{\@setkeywords}}{}{}{}
\apptocmd{\@setabstracta}{%
  \vskip 4pt
  \begingroup
    \footnotesize\leftskip1.25em\rightskip1.25em\parindent\z@
    \ifx\@keywords\@empty\else
      {\scshape\color{paperAccent}Keywords}\enspace\@keywords\par
    \fi
    \ifx\@subjclass\@empty\else
      {\scshape\color{paperAccent}\subjclassname}\enspace\@subjclass\par
    \fi
  \endgroup
  \vskip 10pt
}{}{}
\patchcmd{\@maketitle}{\dimen@34\p@}{\dimen@24\p@}{}{}

\renewcommand{\section}{%
  \@startsection{section}{1}{\z@}%
    {-2.5ex plus -.6ex minus -.2ex}{0.9ex plus .2ex}%
    {\normalfont\Large\bfseries\raggedright}%
}
\renewcommand{\subsection}{%
  \@startsection{subsection}{2}{\z@}%
    {-1.9ex plus -.4ex minus -.2ex}{0.7ex plus .15ex}%
    {\normalfont\large\bfseries\raggedright}%
}
\renewcommand{\@secnumfont}{\bfseries\color{paperAccent}}
\apptocmd{\th@plain}{\thm@headfont{\bfseries\color{paperAccent}}}{}{}
\apptocmd{\th@definition}{\thm@headfont{\bfseries\color{paperAccent}}}{}{}
\makeatother

\def\doi#1{{\small\href{https://doi.org/#1}{\path{doi:#1}}}}
\def\arxiv#1{{\small\href{http://www.arxiv.org/abs/#1}{\path{arXiv:#1}}}}
\def\url#1{{\small\href{#1}{\path{#1}}}}

\theoremstyle{plain}
\newtheorem{theorem}{\bf Theorem}[section]
\newtheorem{proposition}[theorem]{\bf Proposition}
\newtheorem{lemma}[theorem]{\bf Lemma}
\newtheorem{corollary}[theorem]{\bf Corollary}

\newtheorem{open-problem}[theorem]{\bf Open Problem}

\theoremstyle{definition}
\newtheorem{example}[theorem]{\bf Example}

\newtheorem{definition}[theorem]{\bf Definition}
\newtheorem{remark}[theorem]{\bf Remark}

\newcommand{\N}{\mathbb N}
\newcommand{\Z}{\mathbb Z}

\numberwithin{equation}{section}

\renewcommand{\subjclassname}{\textup{2010} Mathematics Subject Classification}

\begin{document}

\title{Topological insights into monoids and module systems II}

\author{Carmelo Antonio Finocchiaro and Doniyor Yazdonov}

\address{Dipartimento di Matematica e Informatica, Universit\`a di Catania,  95125 Catania, Italy}
\email{cafinocchiaro@unict.it}

\address{Department of Mathematics and Scientific Computing, University of Graz,  8010 Graz, Austria}
\email{doniyor.yazdonov@uni-graz.at}



\thanks{The first author was partially supported by GNSAGA, by the research project PIACERI ``ACIVA - Anelli commutativi, loro
	ideali e varietà algebriche'' and by the research project PRIN ``Squarefree Gröbner degenerations, special varieties and related
	topics''. The second author was supported by FWF, Project Number DOC 183-N}

\begin{abstract}
We investigate the interplay between topology and multiplicative ideal
theory in commutative cancellative monoids. For a finitary ideal system
$r$ on a monoid $H$, we prove that the space of $r$-local
$r$-overmonoids is spectral and that the prime $r$-spectrum of $H$
embeds into this space as a topological retract. Given a nonempty
family $\Delta$ of overmonoids, we study the associated $H$-module
system $r_\Delta$. We show that two such systems have the same
finitarization precisely when their defining families have the same
inverse closure. For families of valuation overmonoids, finitarization
is obtained by passing to the constructible closure. We introduce
vacant monoids through inverse density of valuation representations
and characterize them by the uniqueness of a normalized finitary
valuative module system. Every vacant monoid is $t$-local; among
$t$-Pr\"ufer monoids, vacancy is equivalent to being a valuation
monoid, and among Krull monoids it is equivalent to being
$s$-Dedekind. Finally, using the Lorenzen $s$-monoid
$\Lambda_s^+(H)$, we establish a canonical homeomorphism
\[
\textup{Zar}(G|H)
\cong
t\text{-}\operatorname{spec}\bigl(\Lambda_s^+(H)\bigr),
\]
where $G$ is the quotient groupoid of $H$, providing an explicit
multiplicative realization of the Riemann--Zariski space as a prime
$t$-spectrum.
\end{abstract}

\maketitle

\section{Introduction}

Multiplicative ideal theory provides a common framework for studying
integral domains and commutative cancellative monoids. Ideal systems
and module systems encode closure operations compatible with
multiplication and make it possible to investigate prime ideals,
localizations, valuation representations, and Pr\"ufer-like
properties within the same formalism; see \cite{h-c98,halter-koch-2025,h-c11,h-c01}. Topological
methods complement this approach by organizing prime ideals and
overmonoids into spaces whose structure reflects algebraic
properties. In particular, the Zariski, constructible, and inverse
topologies provide different ways of studying families of
localizations and valuation overmonoids; see \cite{dobb87,dobb86,Ca-Da14,Ca14, Ca-Ma-Da15,fin-fon-lop13,da18,doniyor-carmelo1}.

In \cite{doniyor-carmelo1}, we introduced the Riemann--Zariski space
$\textup{Zar}(G|H)$ of a monoid $H$ with quotient groupoid
$G$ and established the spectrality of several spaces associated
with ideal and module systems. The present paper continues this
investigation in three related directions: spaces of local
overmonoids, topological descriptions of finitarization, and
valuation representations of root-closed monoids. We also give a
concrete realization of $\textup{Zar}(G|H)$ as the prime
$t$-spectrum of a naturally associated GCD-monoid.

Our first results concern local overmonoids relative to a finitary
ideal system $r$ on $H$. Let $\mathcal L_r(H)$ denote the space of
$r$-local $r$-overmonoids, endowed with the Zariski topology
generated by the conditions that finitely many elements of $G$
belong to an overmonoid. Using ultrafilter limits, we prove that
$\mathcal L_r(H)$ is spectral (Theorem~\ref{1329}).

We next study the relation between families of overmonoids and
finitary module systems. For a nonempty subset
$\Delta\subseteq \mathcal R(G|H)$, consider the $H$-module system
defined by
\[
A_{r_\Delta}
=
\bigcap_{T\in\Delta}(A\cup\{0\})T
\qquad (A\subseteq G).
\]
Theorem~\ref{1330} shows that, for nonempty families $\Delta$ and $\Sigma$, $(r_\Delta)_{\mathrm{fin}}
=
(r_\Sigma)_{\mathrm{fin}}
$ if and only if $
\overline{\Delta}^{\,\mathrm{inv}}
=
\overline{\Sigma}^{\,\mathrm{inv}},$
where the inverse closures are taken in $\mathcal R(G|H)$.
For a family of valuation overmonoids, we obtain the additional
description
$(r_\Delta)_{\mathrm{fin}}
=
r_{\overline{\Delta}^{\,\mathrm{const}}}$
in Theorem~\ref{1331}. These results identify the topological information
retained by the finitarization of a module system arising from
overmonoids.

Questions concerning valuation overrings and the algebraic
properties of their intersections are discussed in the survey
of Geroldinger, Kim, and Loper
\cite[Section~3]{alfred-kim-loper}.
Our study of valuation representations of commutative monoids
is further motivated by the theory of vacant domains.
An integrally closed domain is called \emph{vacant} if it has
a unique Kronecker function ring; see
\cite{Fabbri2011,FabbriThesis}.
For background on Kronecker function rings, we refer to
\cite{fo-lo-forum,fo-lo-survey}.
Finocchiaro, Fontana, and Loper characterized vacancy through
valuation representations: an integrally closed domain is
vacant precisely when each of its valuation representations
is dense in its Riemann--Zariski space with respect to the
inverse topology
\cite[Corollary~4.16]{fin-fon-lop13}.
This characterization suggests the following multiplicative
analogue: we call a root-closed monoid $H$ \emph{vacant}
if every nonempty family
$\Delta\subseteq\textup{Zar}(G|H)$ satisfying
$$
H=\bigcap_{V\in\Delta}V
$$
is dense in $\textup{Zar}(G|H)$ with respect to the inverse
topology. Root-closedness ensures the existence of such
representations, since the intersection of all valuation
overmonoids of $H$ is its root closure
(Lemma~\ref{lem20081}).

We characterize vacancy by the uniqueness of a finitary valuative
$H$-module system $\rho$ satisfying $\{1\}_\rho=H$
(Proposition~\ref{prop:vacant-valuative-closure}). We then prove that every vacant monoid is
$t$-local (Proposition~\ref{proptlocal}). Consequently, a $t$-Pr\"ufer monoid
is vacant if and only if it is a valuation monoid
(Theorem~\ref{theor1}), while a Krull monoid is vacant if and only if it is
$s$-Dedekind (Corollary~\ref{theor2}). We also show that the free monoid
extension $H[x]$ is vacant precisely when $H$ is a groupoid
(Corollary~\ref{prop438}). These results reveal a distinction between
vacancy for domains and vacancy for their multiplicative monoids:
a vacant domain need not be vacant when regarded solely as a
multiplicative monoid, as illustrated in Remark~\ref{remw}.

Finally, Section~\ref{sec6} relates the Riemann--Zariski space to
Halter-Koch's Lorenzen construction \cite{HK2015}. Starting from the
valuative module system
$b_H=r_{\operatorname{Zar}(G\mid H)}$, we consider the Lorenzen
$s$-monoid $\Lambda_s^+(H)$, which is a reduced cancellative
GCD-monoid. We prove that the canonical valuation-theoretic
correspondence induces a homeomorphism
\[
\textup{Zar}(G|H)
\longrightarrow
t\text{-}\operatorname{spec}\bigl(\Lambda_s^+(H)\bigr)
\]
for the respective Zariski topologies (Theorem~\ref{main1}).
Explicit descriptions of the inverse images of principal open
sets establish the compatibility of the two topologies.
This provides a multiplicative counterpart of the realization
of spaces of valuation domains through Kronecker function rings
and connects the topology of valuation overmonoids directly with
the ideal theory of a GCD-monoid. For an explicit realization of the Riemann--Zariski
space of an integral domain as the prime spectrum of a ring, see \cite{fin-fon-lop13}. For a related construction using patch algebras to realize valuation domains as localizations of a single ring, we refer to \cite[Example~7.7]{Co-Ol25}.

\section{Background}\label{sec:background}

Throughout this paper, a monoid is a commutative multiplicative
semigroup $H$ with identity $1$ and zero element $0$, where
$0\neq 1$ and every nonzero element is cancellative (that is, $ac=bc$ implies $a=b$ for all $a,b\in H$ and $c\in H\setminus\{0\}$).
We denote by $H^\times$ the group of invertible elements of $H$, and we set $H^\bullet=H\setminus\{0\}$.  $H$ is said to be a \textit{groupoid} if $H^\bullet$ is a group. The \textit{quotient groupoid} $G$ of a monoid $H$ is defined by 
\[G=\{a/b: a\in H,  \hspace{0.2cm} b\in H^\bullet\}.\]
 For a set $X$, let $\mathcal P(X)$ and $\mathcal P_{\mathrm{fin}}(X)$
denote its power set and the family of its finite subsets,
respectively.
For $A,B\subseteq G$, put
\[
AB:=\{ab:a\in A,\ b\in B\},
\qquad
(A:B):=\{x\in G:xB\subseteq A\}.
\]
Our notation is consistent with \cite{h-c98,doniyor-carmelo1}, and undefined terminology can be found there.

\medskip
\subsection{Ideal systems and finitarization}

Let $H$ be a monoid. An \textit{ideal system} on $H$ is a map
\[r:\left\{
\begin{array}{rcl}
     \mathcal{P}(H) & \longrightarrow & \mathcal{P}(H) \\
    X & \longmapsto & X_r 
\end{array}
\right.\]
such that the following conditions hold for all subsets $X, Y\subseteq H$ and all elements $c\in H$: 
\begin{enumerate}
    \item[\textbf{(Id1)}] $X\cup\{0\}\subseteq X_r.$
    \item[\textbf{(Id2)}] $X\subseteq Y_r$ implies $X_r\subseteq Y_r.$
    \item[\textbf{(Id3)}] $cX_r=(cX)_r$. 
    \item[\textbf{(Id4)}] $cH\subseteq \{c\}_r.$
\end{enumerate}

These axioms imply monotonicity and idempotence: $
A\subseteq B $ implies $ A_r\subseteq B_r,$ and $(A_r)_r=A_r.$
They also imply
\[
\emptyset_r=\{0\}_r=\{0\},
\qquad
\{a\}_r=aH.
\]

An \emph{integral $r$-ideal} is a subset $I\subseteq H$
satisfying $I_r=I$.
It is \emph{$r$-finitely generated} if $I=E_r$ for some
finite $E\subseteq H$.

Let $G$ be the quotient groupoid of $H$. A subset $X\subseteq G$ is called \textit{$H$-fractional}, if $cX\subseteq H$ for some $c\in H^\bullet$. For an $H$-fractional subset $X\subseteq G$, if $c\in H^\bullet $ is such that $cX\subseteq H$, then we define $X_r=c^{-1}(cX)_r$. A subset $I\subseteq G$ is called a \textit{fractional $r$-ideal}, if there exists an $H$-fractional subset $X\subseteq G$ such that $I=X_r$. For fractional $r$-ideals $I$ and $J$, we put 
$$I\cdot_rJ:=(IJ)_r.$$ A fractional $r$-ideal $I$ is said to be \textit{$r$-invertible}, if there exists a fractional $r$-ideal $J$ such that $I\cdot_r J=H$.

For ideal systems $r$ and $q$ on $H$, write $r\leq q$ if
$A_r\subseteq A_q$ for every $A\subseteq H$.
The \emph{finitarization} of $r$ is the ideal system
$r_{\textup{fin}}$ defined by
\[
A_{r_{\textup{fin}}}
:=
\bigcup_{\substack{E\subseteq A\\E\text{ finite}}}E_r.
\]
We call $r$ \emph{finitary}, or \emph{of finite type}, if
$r=r_{\textup{fin}}$.

\begin{example}
    \leavevmode
    The fundamental examples are the systems $s$, $v$, and $t$. For $A\subseteq\{0\}$, set
$$
A_s=A_v=A_t:=\{0\}.
$$
For a  subset $A\subseteq H$ containing a nonzero element, put
\[
A_{s}:=AH,
\qquad
A_v:=(H:(H:A)),
\qquad
A_t:=
\bigcup_{\substack{E\subseteq A\\E\text{ finite}}}E_v.
\]
Thus $t=v_{\textup{fin}}$.
A $v$-ideal is also called a \emph{divisorial ideal}.
We have $s\leq t\leq v,$
and, for every ideal system $r$,
$s\leq r\leq v,$ and $
r_{\mathrm{fin}}\leq t.$
The systems $s$ and $t$ are finitary, whereas $v$ need not be.
\end{example}
The theory of ideal systems has its roots in Krull's
multiplicative ideal theory \cite{Krull-35}. An axiomatic
formulation in the setting of commutative monoids was
developed by Lorenzen and subsequently generalized by
Aubert; see \cite{h-c11} for a historical account.
Systematic treatments of the theory are given in
\cite{h-c98,halter-koch-2025}.

\medskip
\subsection{Prime $r$-ideals and $r$-locality}
 We denote by $\mathcal{I}_r(H)$ the set of all $r$-ideals of $H$. An $r$-ideal $P\in \mathcal{I}_r(H)\setminus \{H\}$ is called \textit{prime}, if $H\setminus P$ is a multiplicatively closed subset of $H$. We denote by $r$-$\textup{spec}(H)$ the set of all prime $r$-ideals of $H$.
A \textit{maximal $r$-ideal} is an integral $r$-ideal maximal
among the proper integral $r$-ideals.
The set of such ideals is denoted by
$r\text{-}\textup{max}(H)$.

The monoid $H$ is \emph{$r$-local} if it has exactly one
maximal $r$-ideal.
When $r$ is finitary, every proper $r$-ideal is contained
in an $r$-maximal ideal, and
$H$ is $r\textup{-local}$ if and only if
$\mathfrak{m}_H:=H\setminus H^\times$ is an $r\text{-ideal}.$
In this case the unique maximal $r$-ideal is
$H\setminus H^\times$.
The finitary hypothesis is understood whenever this
characterization is used.

\medskip
\subsection{$H$-module systems and overmonoids}

Let $G$ be the quotient groupoid of $H$. An $\textit{H-module system}$ on $G$ is a map 
\[r:\left\{
\begin{array}{rcl}
     \mathcal{P}(G) & \longrightarrow & \mathcal{P}(G) \\
    A & \longmapsto & A_r 
\end{array}
\right.\]
such that the following conditions are satisfied for all subsets $A,B$ of $G$ and all elements $c\in G$:
\begin{enumerate}
    \item[\textbf{(Id1)}] $A\cup\{0\}\subseteq A_r.$
    \item[\textbf{(Id2)}] $A\subseteq B_r$ implies $A_r\subseteq B_r.$
    \item[\textbf{(Id3)}] $cA_r=(cA)_r$.
    \item[\textbf{(M4)}] $HA_r=A_r.$
\end{enumerate}

Finitarization and the finite-type property for
$H$-module systems are defined by the same formula,
with subsets of $G$ in place of subsets of $H$.

Module systems were introduced by Franz Halter-Koch in
\cite{h-c01}. Their theory has since developed in parallel
with that of semistar operations on integral domains,
their ring-theoretic counterparts; see
\cite{bag-fon04,fon-lop03,fon-jar-san04}.
For further background on semistar operations, see
\cite{Ca-Da14,fo-lo-survey, fo-lo-jpaa-2009,Ok-Ma94,da18}.

An \emph{overmonoid} of $H$ is a submonoid $T$ satisfying
$H\subseteq T\subseteq G$.
Given an ideal system $r$ on $H$, an overmonoid $T$ is an
\emph{$r$-overmonoid} if $E_r\subseteq T$ for every finite $E\subseteq T.$
We denote the family of $r$-overmonoids by
$\mathcal R_r(G| H)$ and $\mathcal{R}(G|H)$ denotes the set of all overmonoids of $H$.

\medskip
Here we present an important example of an $H$-module system.
\begin{example}\label{mainexample1298}
   Let $\Delta\subseteq \mathcal{R}(G|H)$ be a nonempty subset. Then the map $r_\Delta$ on $\mathcal{P}(G)$ defined by 
    \[
    r_\Delta: \mathcal{P}(G) \longrightarrow \mathcal{P}(G), \quad A \longmapsto \bigcap_{S \in \Delta} S(A\cup\{0\})
\] is an  $H$-module system on $G$.
\end{example}

\medskip
\subsection{Valuation monoids and ideal-theoretic classes}
Let $H$ be a monoid and $G$ be its quotient groupoid. Then we call

\begin{itemize}

    \smallskip
   \item  $\widetilde{H}=\{x\in G \mid x^N\in H \textup{ for some } N\in \N\}$ the \textit{root closure} of $H$, and
   
   \smallskip
   \item $\widehat{H}=\{x\in G \mid \exists c\in H^\bullet \textup{ such that } cx^n\in H \textup{ for all } n\in \N\}$ the \textit{complete integral closure} of $H$.
\end{itemize}
Note that $H\subseteq \widetilde{H}\subseteq \widehat{H}\subseteq G$.
The monoid $H$ is called  \textit{root closed} if $H=\widetilde{H}$, and \textit{completely integrally closed} if $H=\widehat{H}$.

A monoid $H$ is called 
\begin{itemize}
    \item \textit{valuation monoid} if $x\in H$ or $x^{-1}\in H$ for all $x\in G^\bullet$.
    \item  \emph{$r$-Noetherian}  if it satisfies the ascending chain condition on integral $r$-ideals.
    \item \textit{$r$-Prüfer} if every nonzero $r$-finitely generated $r$-ideal is $r$-invertible.
    \item \emph{$r$-Dedekind} if every nonzero integral $r$-ideal is $r$-invertible.
    \item \textit{Krull} if it is a completely integrally closed $v$-Noetherian monoid.
    \item \textit{$t$-Bezout} if every nonzero $t$-finitely generated $t$-ideal is principal.
   \item \textit{GCD-monoid} if every nonempty finite subset of
$H^\bullet$ has a greatest common divisor.
\end{itemize}

An integral domain is called a \textit{Prüfer domain}
if every nonzero finitely generated ideal  is
invertible; see \cite{Ch25a,Fo-Hu-Pa97}.

A \textit{Prüfer $v$-multiplication
domain}, abbreviated PvMD, is a domain in which every nonzero finitely generated ring ideal is $t$-invertible.

\medskip
\subsection{Zariski, constructible, and inverse topologies}

 Let \(H\) be a monoid. For each subset \(X\subseteq H\), define
\[
\mathbf{V}_r(X)
=\{P\in r\text{-}\operatorname{spec}(H):X\subseteq P\}.
\]
The family \(\{\mathbf{V}_r(X):X\subseteq H\}\) constitutes the closed sets of a topology on \(r\text{-}\operatorname{spec}(H)\), called the \emph{Zariski topology}. Indeed, $\mathbf{V}_r(H)=\emptyset,\hspace{0.1cm}
\mathbf{V}_r(\{0\}_r)=r\text{-}\operatorname{spec}(H),$
and, for any subsets $X,Y\subseteq H$,
$\mathbf{V}_r(X)\cup\mathbf{V}_r(Y)=\mathbf{V}_r(XY).$
 Moreover, for every family \(\{X_\lambda\}_{\lambda\in I}\) of subsets of \(H\),
\[
\bigcap_{\lambda\in I}\mathbf{V}_r(X_\lambda)
=
\mathbf{V}_r\!\left(
\left(\bigcup_{\lambda\in I}X_\lambda\right)_r
\right).
\]
For \(f\in H\), the set
\[
\mathbf{D}_r(f)
=r\text{-}\operatorname{spec}(H)\setminus\mathbf{V}_r(\{f\})
\]
is called a \emph{principal open set}. These sets form a basis for the Zariski topology on $r\textup{-spec}(H)$.

Let $G$ be the quotient groupoid of $H$.  Equip $\mathcal{R}(G| H)$ with the topology generated by the subbasic open sets
\[
U(x)=\{S\in\mathcal{R}(G|H):x\in S\},
\qquad x\in G.
\]
Let $\textup{Zar}(G| H)$ be the subset of $\mathcal{R}(G| H)$ consisting of valuation submonoids of \(G\). The topology inherited from \(\mathcal{R}(G|H)\) is called the \textit{Zariski topology} on $\textup{Zar}(G|H)$. Equipped with this topology, $\textup{Zar}(G| H)$ is known as the \textit{Riemann–Zariski space} of $G$ over $H$.  Its basic Zariski-open sets are denoted by
\[
U(F):=\{V\in\textup{Zar}(G| H):F\subseteq V\},
\qquad F\in\mathcal P_{\mathrm{fin}}(G),
\]
and we abbreviate $U(\{x\})$ to $U(x)$.

A space is \emph{spectral} if it is $T_0$, quasi-compact,
has a basis of quasi-compact open sets closed under finite
intersections, and every irreducible closed subset has
a generic point. The Riemann-Zariski space is spectral, and the sets $U(F)$ are quasi-compact. For background on spectral spaces, we refer to \cite{dickman19,Ca14,Ca-Ma-Da15,hoch69}.

Let $X$ be a spectral space.
Its \emph{constructible topology}, also called the
\emph{patch topology}, is generated by the quasi-compact
Zariski-open subsets and their complements.
It is compact and Hausdorff. Let $Y$ be a subset of $X$.
We denote by
$\overline{Y}^{\,\mathrm{const}}$ the closure of $Y$ with respect to the constructible topology.
In particular, each $U(F)$ is clopen in the constructible
topology on $\textup{Zar}(G|H)$.

The \emph{inverse topology} on $X$ is the topology whose
closed sets are arbitrary intersections of quasi-compact
Zariski-open subsets.
Thus
\[
\overline{Y}^{\,\mathrm{inv}}
=
\bigcap
\{U:Y\subseteq U,\ U\text{ is quasi-compact and
Zariski-open in }X\}.
\]

\medskip
\subsection{Ultrafilters}

A \emph{filter} on a nonempty set $C$ is a nonempty family
$\mathscr F\subseteq\mathcal P(C)$ such that
$\emptyset\notin \mathscr F$, it is closed under finite
intersections, and $A\in\mathscr F, A\subseteq B\subseteq C
$ implies $ B\in \mathscr F.$
An \emph{ultrafilter} is a filter maximal under inclusion.
Equivalently, for every $A\subseteq C$, exactly one of
$A$ and $C\setminus A$ belongs to $\mathscr F$.
For example, each $c\in C$ determines the principal
ultrafilter
\[
\mathscr F_c:=\{A\subseteq C:c\in A\}.
\]

Let $C\subseteq X$, let $\mathscr B$ be a family of
subsets of $X$, and let $\mathscr F$ be an ultrafilter
on $C$.
The corresponding \emph{ultrafilter limit set} is
\[
C_{\mathscr B}(\mathscr F)
:=
\{x\in X:
x\in B\Longleftrightarrow B\cap C\in \mathscr F
\text{ for every }B\in\mathscr B\}.
\]

\medskip
\begin{lemma}[\cite{Ca14}, Corollary 3.3]\label{spectral}
    Let $X$ be a topological space. Then $X$ is a spectral space if and only if $X$ is $T_0$ and has a subbasis $\mathcal{S}$ of open sets such that for any ultrafilter $\mathscr{U}$ on $X$, the ultrafilter limit set $X_\mathcal{S}(\mathscr{U})$ is nonempty.
\end{lemma}

\medskip
\subsection{Examples and the connection with domains}

Let $D$ be an integral domain with quotient field $K$.  In this subsection, we
demonstrate the connection of monoid theory with classical ring
theory in two ways: by considering the multiplicative monoid of
$D$, and by considering multiplicative structures formed by its
ideals.  Monoid theory provides both a common language for
results concerning domains and a framework for studying the
multiplicative structure of their ideals; see \cite{alfred-azeem, halter-koch-2025,h-c03,h-c01,HalterKoch2011}.

We first regard $D$ as a multiplicative monoid. On $D$, ordinary
ideal generation defines the finitary ideal system called the
\textit{$d$-system}:
$$
A_d=\sum_{a\in A}aD
\qquad (A\subseteq D).
$$
We have $s\leq d\leq t\leq v,$
and the distinction between $s$ and $d$ records the additional
requirement of closure under addition; see \cite{halter-koch-2025}. In particular,
the prime $d$-ideals are precisely the usual prime ideals of the
domain, and the $d$-overmonoids of $D$ in $K$ are precisely its
overrings.  Thus, suitable choices
of ideal systems recover familiar ring-theoretic constructions
within the monoid-theoretic framework.

Several important classes of domains can also be characterized
through their multiplicative monoids.

\medskip
\begin{lemma}\label{verbvier}
For a domain $D$, the following correspondences hold:
\begin{enumerate}
    \item\label{sai} $D$ is a valuation domain if and only if $D$ is a
    valuation monoid, equivalently an $s$-Pr\"ufer monoid.

    \item\label{fgw} If $D$ is a Pr\"ufer domain, then $D$ is a
    $t$-Pr\"ufer monoid.

    \item $D$ is a PvMD if and only if $D$ is a
    $t$-Pr\"ufer monoid.

    \item $D$ is a Krull domain if and only if $D$ is a
    Krull monoid.
\end{enumerate}
\end{lemma}

\begin{proof}
\begin{enumerate}
    \item The first equivalence follows directly from the definitions. The second equivalence holds for arbitrary monoids (\cite[Theorem 17.1]{h-c98}).
    \item  See \cite[Theorem 17.3]{h-c98}.
    \item See \cite[Definition 17.1.c]{h-c98}.
    \item See \cite{Wa84a}.
\end{enumerate}
\end{proof}

We next consider ideals of $D$ as elements of a multiplicative
structure. Let $r$ be an ideal system on $D$. Under the
$r$-multiplication
$$
I\cdot_r J:=(IJ)_r,
$$
the set $\mathcal I_r(D)$ of integral $r$-ideals is a commutative
semigroup with identity $D$ and absorbing element $\{0\}$. In the case $r=d$, its $d$-closure is the usual product of ring ideals. The semigroup $\mathcal I_r(D)$ need not be cancellative. To obtain a
monoid satisfying our standing conventions, we consider the
subsemigroup
$$
\mathcal I_r^\star(D)
:=
\{I\in \mathcal I_r(D):
I\text{ is }r\text{-invertible}\}\cup \{\{0\}\}.
$$
Its elements are integral ideals, although their inverses are
allowed to be fractional $r$-ideals. Cancellation follows by
multiplying an equality by a fractional $r$-inverse. 

\medskip
Next we demonstrate some results concerning these ideal
monoids.

\medskip
\begin{lemma} Let $D$ be a domain.
\begin{enumerate}
    \item  Let $r$ be an ideal system on $D$
such that $\mathcal I_r(D)\subseteq \mathcal I_d(D)$. Then $D$ is a Krull domain if and only if $\mathcal I_r^\star(D)$ is a Krull monoid.
\item If $D$ is a Prüfer domain, then the monoid
$\mathcal I_d^\star(D)$ is a $t$-Prüfer monoid.
\end{enumerate}
\end{lemma}
\begin{proof}
    \begin{enumerate}
        \item This is \cite[Theorem 4.5]{alfred-azeem}.
        \item $\mathcal I_d^\star(D)$ is a GCD-monoid
\cite[Theorem~3.5(3)]{HalterKoch2011}, or equivalently a $t$-B\'ezout monoid
(\cite[Theorem 17.1]{h-c98}), and every $t$-B\'ezout monoid is
$t$-Pr\"ufer. Here the $t$-system is the one associated with
the monoid $\mathcal I_d^\star(D)$ itself.

    \end{enumerate}
\end{proof}

These results allow monoid-theoretic methods to be applied
directly to the multiplication and factorization of ideals.
In particular, they connect properties of a domain with
structural properties of a monoid whose elements are its
ideals.

\begin{example}
The correspondences above give the following examples and
distinctions.
\begin{enumerate}
    \item Let
$$
R=\operatorname{Int}(\mathbb Z)
=\{f\in\mathbb Q[x]:f(\mathbb Z)\subseteq\mathbb Z\}
$$
be the ring of integer-valued polynomials over $\Z$.
Then  $R$ is a two-dimensional Prüfer domain, so its multiplicative monoid is $t$-Prüfer and $d=t$. Nevertheless,
$$
\{2,3\}_s
=
2R\cup3R
\subsetneq
\{2,3\}_d
=
\{2,3\}_t
=
R.$$
Moreover, $R\cap\mathbb Q=\mathbb Z$, so neither $2/3$ nor
$3/2$ belongs to $R$. Hence its multiplicative monoid is not
a valuation monoid and therefore is not $s$-Prüfer.
Thus the distinction between ideal systems remains significant
even when the underlying monoid comes from a  domain.

    \item Let $D$ be a Dedekind domain which is not a
    principal ideal domain. Every nonzero integral ideal
    of $D$ is invertible and has a unique factorization
    into nonzero prime ideals. Consequently,
    $\mathcal I_d^\star(D)$ is a factorial monoid, although the
    multiplicative monoid of $D$ is not factorial.

    \item Valuation overmonoids of a domain need not be valuation
domains, even when the domain is a polynomial ring over a field.
Let $K$ be a field and consider
$$
V:=\{0\}\cup
\left\{
\frac{f}{g}:
f,g\in K[x]^\bullet,\ \deg f\geq\deg g
\right\}.
$$
The difference $\deg f-\deg g$ is independent of the
representation of $f/g$ and is additive under multiplication.
Consequently, $V$ is an overmonoid of $K[x]$. Moreover, for every
nonzero $f/g\in K(x)$, either $f/g\in V$ or $g/f\in V$, so $V$
is a valuation monoid. However,
$$
\frac{x}{x+1}\in V,
\qquad
-1\in V,
\qquad
\frac{x}{x+1}-1=-\frac{1}{x+1}\notin V.
$$
Thus $V$ is not closed under addition and hence is not a
valuation domain. This shows that the Riemann-Zariski space
of the multiplicative monoid of $K[x]$ contains valuation
overmonoids that do not occur in its ring-theoretic
Riemann-Zariski space.
\end{enumerate}
\end{example}

\bigskip
\section{Spaces of $r$-local $r$-overmonoids}

Let $H$ be a monoid, let $G$ be its quotient groupoid, and
let $r$ be a finitary ideal system on $H$. Since every finite subset $E\subseteq G$ is $H$-fractional, we may extend $r$ to all subsets of $G$ by setting
$$
A_{\bar r}
:=
\bigcup_{\substack{E\subseteq A\\E\text{ finite}}}E_r
\qquad(A\subseteq G).
$$
This is a finitary $H$-module system on $G$. Since $r$
is finitary, $\bar r$ agrees with the previously defined
$r$-closure on $H$-fractional subsets of $G$. In particular,
$E_{\bar r}=E_r$  for every $E\in \mathcal{P}_{\textup{fin}}(G)$.
An overmonoid $T$ of $H$ is therefore an $r$-overmonoid
if and only if $T_{\bar r}=T.$ For an $r$-overmonoid $T$, define
$$
r_T:\mathcal P(T)\longrightarrow\mathcal P(T),
\qquad
A_{r_T}:=(AT)_{\bar r}.
$$
Then $r_T$ is a finitary ideal system on $T$.
We call $T$ \textit{$r$-local} if it is $r_T$-local.
Since $\mathfrak m_TT=\mathfrak m_T$, we have
$
(\mathfrak m_T)_{r_T}
=
(\mathfrak m_TT)_{\bar r}
=
(\mathfrak m_T)_{\bar r}.
$
The characterization of locality for finitary ideal systems
therefore gives
$$
\begin{aligned}
T\text{ is }r\text{-local}
&\Longleftrightarrow
(\mathfrak m_T)_{r_T}=\mathfrak m_T\\
&\Longleftrightarrow
(\mathfrak m_T)_{\bar r}=\mathfrak m_T\\
&\Longleftrightarrow
E_r\subseteq\mathfrak m_T
\text{ for every finite }E\subseteq\mathfrak m_T.
\end{aligned}
$$
In this case, $\mathfrak m_T$ is the unique maximal
$r_T$-ideal of $T$.

 We endow $\mathcal R_r(G| H)$ with \textit{the Zariski topology} having as a basis the sets
\[
\mathcal{B}(F):=\{T\in \mathcal R_r(G| H): F\subseteq T\}, \qquad F\in \mathcal{P}_{\mathrm{fin}}(G).\]

Let $\mathcal L_r(H):=\mathcal{L}_r(G|H)\subseteq \mathcal R_r(G| H)$ be the subspace consisting of all $r$-local $r$-overmonoids of $H$. On the subspace $\mathcal L_r(H)$, we use the same notation
$\mathcal B(F)$ for the restricted basic open set
$$
\mathcal B(F):=
\{T\in\mathcal L_r(H):F\subseteq T\}.
$$

Throughout this section, locality of an $r$-overmonoid
$T$ is understood with respect to $r_T$, while $E_r$
for a finite subset $E\subseteq G$ denotes its closure
under the fractional extension of the original ideal
system on $H$.
%%%%%%%%%%%%%%%%%%%%%%%%%%%%%%%%%%%%%%%%%%%%%%

\medskip
\begin{lemma}\label{lem:localization-retraction}
Let $H$ be a  monoid, let $G$ be its
quotient groupoid, and let $r$ be a finitary ideal system on $H$. Then the maps
\[
\alpha:r\text{-}\operatorname{spec}(H)\longrightarrow
       \mathcal L_r(H),
\qquad
\mathfrak p\longmapsto H_{\mathfrak p},
\]
and
\[
\beta:\mathcal L_r(H)\longrightarrow
      r\text{-}\operatorname{spec}(H),
\qquad
S\longmapsto\mathfrak m_S\cap H,
\]
are well defined and continuous. Moreover, $\alpha$ is a
topological embedding and
\[
\beta\circ\alpha
  =\operatorname{id}_{r\text{-}\operatorname{spec}(H)}.
\]
Thus, after identifying $r\text{-}\operatorname{spec}(H)$
with its image under $\alpha$, the map $\beta$ is a
topological retraction.
\end{lemma}

\begin{proof} 

We first show that $\alpha$ is well defined.
Fix $\mathfrak p\in r\text{-}\operatorname{spec}(H)$.
The localization $H_{\mathfrak p}$ satisfies
$H_{\mathfrak p}\setminus H_{\mathfrak p}^{\times}
   =\mathfrak pH_{\mathfrak p},
$ and  $\mathfrak pH_{\mathfrak p}\cap H=\mathfrak p.$
If $E\subseteq H_{\mathfrak p}$ is finite, there exists
$s\in H\setminus\mathfrak p$ such that $sE\subseteq H$.
The axioms of an ideal system give $sE_r=(sE)_r\subseteq H,$
whence $E_r\subseteq s^{-1}H\subseteq H_{\mathfrak p}.$
Thus $H_{\mathfrak p}$ is an $r$-overmonoid.

Now let $E\subseteq\mathfrak pH_{\mathfrak p}$ be finite.
Choosing a common denominator, we obtain
$s\in H\setminus\mathfrak p$ such that $sE\subseteq\mathfrak p$.
Since $\mathfrak p_r=\mathfrak p$, $sE_r=(sE)_r\subseteq\mathfrak p_r=\mathfrak p.$
Therefore $E_r\subseteq s^{-1}\mathfrak p
    \subseteq\mathfrak pH_{\mathfrak p}.$
By finitarity, the nonunits of $H_{\mathfrak p}$ form an
$r$-ideal. Hence $H_{\mathfrak p}$ is $r$-local, with
$\mathfrak m_{H_{\mathfrak p}}
   =\mathfrak pH_{\mathfrak p}.$

We next show that $\beta$ is well defined.
Let $S\in\mathcal L_r(H)$ and put
$\mathfrak q:=\mathfrak m_S\cap H$.
Since
$\mathfrak m_S=S\setminus S^\times$
is a proper prime ideal of the underlying monoid,
$\mathfrak q$ is a proper prime ideal of $H$.
For every finite $E\subseteq\mathfrak q$, we have
$E_r\subseteq\mathfrak m_S$ and $E_r\subseteq H.$
Thus $E_r\subseteq\mathfrak q$.
Since $r$ is finitary, $\mathfrak q_r=\mathfrak q$,
so $\mathfrak q\in r\text{-}\operatorname{spec}(H)$.

To prove continuity of $\alpha$, fix $x\in G$.
For every $\mathfrak p\in r\text{-}\operatorname{spec}(H)$,
$x\in H_{\mathfrak p}$ if and only if there exists $s\in H\setminus\mathfrak p$ such that $sx\in H.$ Consequently,
\[
\alpha^{-1}\bigl(\mathcal B(\{x\})\bigr)
   =\bigcup_{s\in H^\bullet, sx\in H}\mathbf D_r(s),
\]
which is open. Taking finite intersections proves
continuity of $\alpha$.

For every nonzero $a\in H$, we have
\begin{align*}
\beta^{-1}(\mathbf D_r(a))
 &=\{S\in\mathcal L_r(H):a\notin\mathfrak m_S\}\\
 &=\{S\in\mathcal L_r(H):a\in S^\times\}\\
 &=\{S\in\mathcal L_r(H):a^{-1}\in S\}\\
 &=\mathcal B(\{a^{-1}\}).
\end{align*}
Hence $\beta$ is continuous.

Finally, for every $\mathfrak p\in
r\text{-}\operatorname{spec}(H)$,
\[
(\beta\circ\alpha)(\mathfrak p)
 =\mathfrak m_{H_{\mathfrak p}}\cap H
 =\mathfrak pH_{\mathfrak p}\cap H
 =\mathfrak p.
\]
Thus $\beta\circ\alpha=\operatorname{id}$.
In particular, $\alpha$ is injective, and its inverse
on its image is the restriction of the continuous map
$\beta$. Therefore $\alpha$ is a topological embedding,
and the asserted retraction follows.
\end{proof}

\medskip
\begin{lemma}\label{lem123789}
For $C\subseteq\mathcal L_r(H)$ and an ultrafilter
$\mathscr U$ on $C$, define
\[
T_{\mathscr U}:=
\{x\in G:\mathcal{B}(\{x\})\cap C\in\mathscr U\}.
\]

\begin{enumerate}
    \item\label{item1} The set $T_{\mathscr U}$ is an $r$-overmonoid of $H$.
    \item\label{item2} The set $T_{\mathscr U}$ is $r$-local.
In particular, $T_{\mathscr U}\in\mathcal L_r(H)$.
\end{enumerate}

\end{lemma}

\begin{proof} 1. 
First we show that $T_{\mathscr U}$ is an overmonoid of $H$. Since every $T\in\mathcal L_r(H)$ contains $H$, for each $h\in H$ we have $\mathcal{B}(\{h\})\cap C = C \in \mathscr{U},$
hence $h\in T_{\mathscr{U}}$. Thus $H\subseteq T_{\mathscr{U}}$.
Let $x,y\in T_{\mathscr{U}}$. Then $\mathcal{B}(\{x\})\cap C,\ \mathcal{B}(\{y\})\cap C \in \mathscr{U},$
so $\mathcal{B}(\{x,y\})\cap C \in \mathscr{U}.$
Since $\mathcal{B}(\{x,y\})\subseteq \mathcal{B}(\{xy\})$, we obtain
$\mathcal{B}(\{xy\})\cap C \in \mathscr{U},$
hence $xy\in T_{\mathscr{U}}$. Therefore $T_{\mathscr{U}}$ is an overmonoid of $H$.

Next we show that $T_{\mathscr U}$ is $r$-closed.
Let $E\subseteq T_{\mathscr{U}}$ be finite and let $x\in E_r$. Then $\mathcal{B}(E)\cap C \in \mathscr{U}.$
Every $T\in \mathcal{B}(E)\cap C$ contains $E$, hence contains $E_r$ since it is an $r$-overmonoid. Thus $x\in T$ for all such $T$, so
$\mathcal{B}(E)\cap C \subseteq \mathcal{B}(\{x\})\cap C.$
Since $\mathscr{U}$ is upward closed, $\mathcal{B}(\{x\})\cap C\in \mathscr{U}$, hence $x\in T_{\mathscr{U}}$. Therefore $T_{\mathscr{U}}$ is an $r$-overmonoid.\\
2. Let $\mathfrak m:=T_{\mathscr{U}}\setminus T_{\mathscr{U}}^\times.$
We show that $\mathfrak m_{\bar{r}}=\mathfrak m$ . Let $E\subseteq \mathfrak m$ be finite and let $x\in E_r$. If $E\subseteq\{0\}$, then $E_r=\{0\}\subseteq\mathfrak m$.
Otherwise, replacing $E$ by $E\setminus\{0\}$ does not change
its $r$-closure, so we may assume that $E$ is nonempty and
$E\subseteq\mathfrak m\setminus\{0\}$. By (\ref{item1}), $x\in T_{\mathscr{U}}$. Suppose by contradiction that $x\in T_{\mathscr{U}}^\times$. Then $x^{-1}\in T_{\mathscr{U}}$, so
$\mathcal{B}(\{x\})\cap C,\ \mathcal{B}(\{x^{-1}\})\cap C \in \mathscr{U}.$
For each $e\in E$, since $e\notin T_{\mathscr{U}}^\times$, we have $e^{-1}\notin T_{\mathscr{U}}$, hence
$\mathcal{B}(\{e^{-1}\})\cap C \notin \mathscr{U},$
so its complement in $C$ belongs to $\mathscr{U}$. Thus the set
\[
\mathcal{D} := \mathcal{B}(E\cup\{x,x^{-1}\})\cap C \ \cap\ \bigcap_{e\in E} \bigl(C\setminus \mathcal{B}(\{e^{-1}\})\bigr)
\]
belongs to $\mathscr{U}$, hence is nonempty. Let $T\in \mathcal{D}$. Then:
\begin{itemize}
\item $E\subseteq T$,
\item each $e\in E$ is a nonunit of $T$,
\item $x\in E_r\subseteq T$,
\item $x$ is a unit of $T$.
\end{itemize}
Multiplying the inclusion $x\in E_r$ by $x^{-1}$ and using stability of $r$ under multiplication by units, we obtain
 $1\in (x^{-1}E)_r.$
But every element of $x^{-1}E$ is a nonunit of $T$, contradicting the fact that $T$ is $r$-local.  Hence $x\notin T_{\mathscr U}^{\times}$, and thus
$x\in\mathfrak m$. Therefore
$\mathfrak m_{\bar r}=\mathfrak m$.
By the characterization of locality established above,
$T_{\mathscr U}$ is $r$-local.
\end{proof}

\medskip
\begin{lemma}\label{lem:ultrafilter-limit}
The space $\mathcal L_r(H)$ is $T_0$. Moreover, for every
$C\subseteq\mathcal L_r(H)$ and every ultrafilter
$\mathscr U$ on $C$, the point $T_{\mathscr U}$ satisfies
\[
T_{\mathscr U}\in\mathcal{B}(F)
\quad\Longleftrightarrow\quad
\mathcal{B}(F)\cap C\in\mathscr U
\]
for every $F\in\mathcal P_{\mathrm{fin}}(G)$.
\end{lemma}

\begin{proof}
By Lemma \ref{lem123789}(\ref{item2}),
$T_{\mathscr U}\in\mathcal L_r(H)$.
For every finite $F\subseteq G$, we have
\[
\begin{aligned}
T_{\mathscr U}\in\mathcal{B}(F)
&\Longleftrightarrow F\subseteq T_{\mathscr U}\\
&\Longleftrightarrow
\mathcal{B}(\{x\})\cap C\in\mathscr U
\text{ for every }x\in F\\
&\Longleftrightarrow
\mathcal{B}(F)\cap C\in\mathscr U.
\end{aligned}
\]
The last equivalence follows from closure of
$\mathscr U$ under finite intersections and upward
inclusion. Thus $T_{\mathscr U}$ is a
$\mathscr U$-limit point with respect to the basis
$\{\mathcal{B}(F):F\in\mathcal P_{\mathrm{fin}}(G)\}$.

Finally, let $S,T$ be distinct points of
$\mathcal L_r(H)$. There exists an element $x$ belonging
to exactly one of $S$ and $T$, so $\mathcal{B}(\{x\})$
contains exactly one of these points.
Hence $\mathcal L_r(H)$ is $T_0$.
\end{proof}

\bigskip
\begin{theorem}\label{1329}
Let $H$ be a monoid, $G$ its quotient groupoid, and let
$r$ be a finitary ideal system on $H$.
Then $\mathcal L_r(H)$ is a spectral space.
\end{theorem}

\begin{proof}
The family
$\{\mathcal{B}(F):F\in\mathcal P_{\mathrm{fin}}(G)\}$
is a basis closed under finite intersections.
By Lemma~\ref{lem:ultrafilter-limit}, the space
$\mathcal L_r(H)$ is $T_0$, and every ultrafilter on
each of its subsets has a limit point with respect
to this basis. The ultrafilter criterion
\ref{spectral} therefore implies that
$\mathcal L_r(H)$ is spectral.
\end{proof}

\medskip

\begin{remark}
Let $D$ be an integral domain with quotient field $K$, and let
$\mathcal L(K|D)$ denote the set of all local overrings of
$D$, endowed with the Zariski topology. Taking $H$ to be the
multiplicative monoid of $D$ and $r=d$, the ideal system given
by ordinary ideal generation, Theorem~\ref{1329} implies that
$\mathcal L(K|D)$ is spectral.
\end{remark}

\bigskip
\section{The finitary closure of $r_\Delta$}

Let $H$ be a monoid with the quotient groupoid $G$. For a given nonempty collection $\Delta$ of overmonoids of $H$, consider the $H$-module system $r_\Delta$ defined in Example \ref{mainexample1298}. Recall that, as usual, for every subset $X$ of $G$ and every overmonoid $S$ of $H$, 
$$
XS:=\bigcup_{x\in X}xS. 
$$
Since every overmonoid is $s$-local, we have
$\mathcal R(G|H)=\mathcal L_s(H).$
Thus $\mathcal R(G|H)$ is spectral by Theorem~\ref{1329}.
For a finite subset $F\subseteq G$, write
$$
U(F):=\{T\in\mathcal R(G|H):F\subseteq T\}.
$$
This basic open set has the least member $H[F]$ and is
therefore quasi-compact.

\medskip
 We start with an elementary remark, immediately following from the definitions. 

\begin{remark}\label{rem1} Consider a nonempty subset $A\subseteq G^\bullet$, fix an element $x\in G$ and let $\Gamma_{x,A}:=\bigcup_{a\in A}U(xa^{-1})$. Then 
$$
A_{r_\Delta}=\{x\in G\mid \Delta\subseteq \Gamma_{x,A }\}. 
$$
Notice that in the case $A$ is finite, then $\Gamma_{x,A}$ is quasi-compact open in $\mathcal R(G|H)$, with respect to the Zariski topology. 
\end{remark}

In the next result, we will provide a topological description of when two $H$-module systems of the type $r_\Delta$ have the same finitary closure.

\medskip
\begin{theorem}\label{1330} Let $H$ be a monoid with quotient groupoid $G$ and let $\Delta,\Sigma$ be nonempty subsets of $\mathcal R(G|H)$. Then 
$$
(r_{\Delta})_{\rm fin}=(r_{\Sigma})_{\rm fin} \iff \overline{\Delta}^{\rm inv}=\overline{\Sigma}^{\rm inv}. 
$$
\end{theorem}
\begin{proof}
First assume that $(r_{\Delta})_{\rm fin}=(r_{\Sigma})_{\rm fin}$ and let
$$
\mathscr C:=\left\{\bigcup_{i=1}^nU(a_i)\mid a_i\in G^\bullet, n\geq 1\right\}. 
$$
In particular, $\mathscr C$ consists of quasi-compact open subspaces of $\mathcal R(G|H)$, with respect to the Zariski topology. We want to show the following

\textbf{Claim.} If $\Omega\in\mathscr C$, then $\Delta\subseteq \Omega$ if and only if $\Sigma\subseteq \Omega$. 

As a matter of fact, let $\Omega:=\bigcup_{i=1}^nU(a_i)$, where $a_1,\ldots,a_n\in G^\bullet$, and let $A:=\{a^{-1}_i\mid 1\leq i\leq n \}$. Then, in view of Remark \ref{rem1}, we have 
$$
\Delta\subseteq\Omega=\Gamma_{1,A}\iff 1\in A_{r_\Delta}=A_{(r_\Delta)_{\rm fin}}=A_{(r_\Sigma)_{\rm fin}}=A_{r_\Sigma}\iff \Sigma\subseteq \Omega,
$$
proving the claim. 

Now let $\Xi$ be any quasi-compact open subspace of $\mathcal R(G|H)$. Keeping in mind the fact that the collection $\mathscr A:=\{U(F)\mid F\subseteq G, F\mbox{ finite} \}$ of open sets is a basis of the Zariski topology, it follows that $\Xi$ is a finite union of sets in $\mathcal A$, say $\Xi=\bigcup_{k=1}^m\bigcap_{j=1}^{n_k}U(a_{kj})$, for suitable elements $a_{kj}\in G$ that can be clearly supposed nonzero, without loss of generality. For every $(j_1,\ldots,j_m)\in P:=\prod_{k=1}^m\{1,\ldots, n_k\}$, let $\Phi_{(j_1,\ldots,j_m)}:=\bigcup_{k=1}^mU(a_{k{j_k}})$. Then obviously $\Xi=\bigcap_{\lambda\in P}\Phi_\lambda$. Since each $\Phi_\lambda\in \mathscr C$, the Claim implies that $\Xi\supseteq \Delta$ if and only if $\Xi\supseteq \Sigma$, and thus $\overline{\Delta}^{\rm inv}=\overline{\Sigma}^{\rm inv}$. 

Conversely, assume that $\overline{\Delta}^{\rm inv}=\overline{\Sigma}^{\rm inv}$, take any subset $X$ of $G$ and let $A$ be a nonempty finite subset of $X^\bullet$. For a given element $x\in G$, the set $\Gamma_{x,A}$ is quasi-compact and open. By assumption, it follows that $\Gamma_{x,A}\supseteq \Delta$ if and only if $\Gamma_{x,A}\supseteq\Sigma$, and thus $A_{r_\Delta}=A_{r_\Sigma}$, in view of Remark \ref{rem1}. This proves that $(r_{\Delta})_{\rm fin}=(r_{\Sigma})_{\rm fin}$. 
\end{proof}

\medskip
The following lemma characterizes the quasi-compactness of a
nonempty subspace $\Delta\subseteq\mathcal{R}(G|H)$ in terms of
the finitarity of $r_\Delta$.

\medskip
\begin{lemma}[{\cite[Theorem~5.1]{doniyor-carmelo1}}]
\label{characterizationajv}
Let $H$ be a monoid with quotient groupoid $G$, and let
$\Delta\subseteq\mathcal{R}(G|H)$ be a nonempty subset.
Then $\Delta$ is quasi-compact in the subspace Zariski topology
if and only if $r_\Delta$ is finitary.
\end{lemma}

\medskip
The next result relates the finitarization of $r_\Delta$ to
the constructible closure of $\Delta$.

\medskip
\begin{theorem}\label{1331}
    Let $\Delta\subseteq \textup{Zar}(G|H)$ be a nonempty subset. Then we have $$(r_\Delta)_{\rm fin}=r_{\bar{\Delta}^{\textup{const}}}$$
\end{theorem}

\begin{proof} Put $C:=\overline{\Delta}^{\mathrm{const}}$.
For every module system $\rho$ under consideration, we have
$A_\rho=(A\setminus\{0\})_\rho$ and $\emptyset_\rho=\{0\}.$
It therefore suffices to compare the closures of nonempty
subsets $A\subseteq G^\bullet$ at elements $x\in G^\bullet$.

 We first prove that $(r_\Delta)_{\textup{fin}}\le r_C.$ Let $A\subseteq G^\bullet$ and let $x\in A_{(r_\Delta)_{\rm fin}}.$
Then there exists a finite subset $E=\{a_1,\dots,a_n\}\subseteq A$
such that $x\in E_{r_\Delta}$.
Hence, for every $S\in\Delta$, there exists $i\in\{1,\dots,n\}$ such that $xa_i^{-1}\in S,$
that is, $S\in \Gamma_{x,E}.$
Therefore $\Delta\subseteq\Gamma_{x,E}.$
Since each $U(xa_i^{-1})$ is clopen in the constructible topology, the finite union $\bigcup_{i=1}^n U(xa_i^{-1})$
is constructibly closed. Hence it contains the constructible closure of
$\Delta$, namely $C$. Thus $C\subseteq\Gamma_{x,E}.$
Let $T\in C$. Then there exists $i$ such that
$xa_i^{-1}\in T,$ whence $x\in Ta_i\subseteq TE\subseteq TA.$
Therefore $x\in \bigcap_{T\in C}TA=A_{r_C}.$
This proves that $(r_\Delta)_{\rm fin}\le r_C.$

Conversely, we prove that $r_C\le (r_\Delta)_{\rm fin}.$
Let $A\subseteq G^\bullet$ and suppose that
$x\in A_{r_C}\setminus\{0\}.$
Then for every $T\in C$, there exists $a\in A$ such that
$xa^{-1}\in T.$
Equivalently, $C\subseteq
\Gamma_{x,A\setminus \{0\}}.$ Now $C$ is constructibly closed in the constructible topology on
$\operatorname{Zar}(G| H)$; since the constructible topology is compact,
$C$ is compact. Therefore the above open cover admits a finite subcover:
there exist $a_1,\dots,a_n\in A$ such that
$C\subseteq
\bigcup_{i=1}^n U(xa_i^{-1}).$
Since $\Delta\subseteq C$, we obtain
$\Delta \subseteq \bigcup_{i=1}^n U(xa_i^{-1}).$
Hence, for every $S\in\Delta$, there exists $i$ such that
$xa_i^{-1}\in S,$
that is, $x\in S\{a_1,\dots,a_n\}.$
Therefore
\[
x\in
\bigcap_{S\in\Delta}S\{a_1,\dots,a_n\}
=
\{a_1,\dots,a_n\}_{r_\Delta}.
\]
Since $\{a_1,\dots,a_n\}\subseteq A$, it follows that
$x\in A_{(r_\Delta)_{\rm fin}}.$
Thus $r_C\le (r_\Delta)_{\rm fin}.$
Combining the two inequalities yields
$(r_\Delta)_{\rm fin}=r_{\overline{\Delta}^{\,\mathrm{const}}}.$
\end{proof}

\medskip
\begin{remark} Theorem \ref{1330} and Theorem \ref{1331} provide monoid-theoretic generalizations of \cite[Theorem 4.9]{fin-fon-lop13} and \cite[Corollary 4.14]{fin-fon-lop13}, respectively. However, the ring-theoretic analogue of Lemma \ref{characterizationajv} fails in general; see \cite[Example 3.6]{Ca-Ma-Da15}.
\end{remark}

\bigskip
\section{Vacant monoids}

In this section, we define and study vacant monoids. A \textit{valuation representation} of $H$ is a nonempty subset $\Delta\subseteq\textup{Zar}(G|H)$ such that $H=\bigcap_{V\in\Delta}V$.

\medskip
    \begin{definition}\label{def-vacant}
    Let $H$ be a monoid and $G$ be its quotient groupoid. Then, we call $H$ a \textit{vacant monoid} if $H$ is root closed and each valuation representation of $H$ is dense in $\textup{Zar}(G|H)$ with respect to the inverse topology.  
\end{definition}

The root-closedness requirement ensures that valuation representations
exist, as the next lemma shows.
\medskip
\begin{lemma}\label{lem20081}
For every monoid $H$,
\[
 \widetilde H=\bigcap_{V\in\textup{Zar}(G|H)}V.
\]
In particular, $H$ admits a valuation representation if and only if it
is root closed.
\end{lemma}
\begin{proof}
Every valuation monoid $V$ is root closed. Indeed, if $x^n\in V$
and $x\notin V$, then $x^{-1}\in V$, so
$x=x^n(x^{-1})^{n-1}\in V$. Thus every valuation overmonoid of $H$
contains $\widetilde H$. Fix $x\in G\setminus\widetilde H$. By Zorn's lemma, choose a
root-closed overmonoid $W$ of $H$ maximal among those omitting $x$.
If neither $y$ nor $y^{-1}$ belongs to $W$ for some $y\in G^\bullet$,
then maximality forces $x$ into the root closures of both $W[y]$
and $W[y^{-1}]$, where $W[y]$ is the overmonoid generated by $W$
and $y$. Hence
$x^n=ay^k, x^m=by^{-\ell}$
for some $a,b\in W^\bullet$, $n,m\ge 1$, and $k,\ell\ge 0$.
Since $W$ is root closed and omits $x$, both $k$ and $\ell$ are
positive. But then $x^{n\ell+mk}=a^\ell b^k\in W$, a contradiction.

Thus $W$ is a valuation overmonoid of $H$ omitting $x$, which
proves the reverse inclusion. The last assertion follows from the
equality and the fact that intersections of root-closed monoids are
root closed.
\end{proof}

\medskip
We next prove two lemmas, the first of which establishes the
existence of a dominating valuation overmonoid.

\medskip
\begin{lemma}\label{lem:dominating}
Let $H$ be a monoid with quotient groupoid $G$.
Then there exists a dominating valuation overmonoid $W$ of $H$, that is, $W^\times\cap H=H^\times.$

\end{lemma}

\begin{proof}
Consider the partially ordered set
\[
\mathscr S:=
\{T: T\in \mathcal{R}(G|H)\text{ and}
                       \ T^\times\cap H=H^\times\},
\]
ordered by inclusion.
It is nonempty, since $H\in\mathscr S$.

Let $\{T_i\}_{i\in I}$ be a nonempty chain in $\mathscr S$,
and put $T:=\bigcup_{i\in I}T_i$.
Then $T$ is an overmonoid of $H$.
If $a\in H\cap T^\times$, then $a^{-1}\in T_i$ for some
$i\in I$. Since $a\in H\subseteq T_i$, we obtain
$a\in T_i^\times\cap H=H^\times.$
The reverse inclusion is immediate, so
$T^\times\cap H=H^\times$.
Thus $T\in\mathscr S$.
By Zorn's lemma, $\mathscr S$ has a maximal element $W$.

We first show that $W$ is root closed in $G$.
Let $x\in G^\bullet$ and suppose that $x^n\in W$ for some
$n\geq 1$.
Consider
\[
W[x]:=\{wx^k:w\in W,\ k\in\mathbb N_0\}.
\]
If $a\in H\cap W[x]^\times$, write
$a^{-1}=wx^k$ with $w\in W$ and $ k\in\mathbb N_0.$
Then $a^{-n}=w^n(x^n)^k\in W,$
and consequently $a^{-1}=a^{n-1}a^{-n}\in W.$
Hence $a\in H\cap W^\times=H^\times$. It follows that $W[x]\in\mathscr S$.
By maximality, $W[x]=W$, so $x\in W$.

Now let $x\in G^\bullet\setminus W$.
Since $W[x]$ strictly contains $W$, maximality implies
that $W[x]\notin\mathscr S$.
Therefore there exists
$a\in H\setminus H^\times$
such that $a\in W[x]^\times.$ Write $a^{-1}=wx^k$ with $w\in W$ and $k\in\mathbb N_0$.
We must have $k\geq 1$, since otherwise $a$ would belong to $H\cap W^\times=H^\times$.
Thus $x^{-k}=aw\in W.$
As $W$ is root closed, $x^{-1}\in W$. Hence $W$ is a dominating valuation overmonoid of $H$.
\end{proof}

\medskip
\begin{lemma}[{\cite[Theorems~17.1(ii) and~15.3(v)]{h-c98}}]\label{important341}
    Let $H$ be a monoid, and let $r$ be a finitary ideal system on $H$.
    Then the following statements hold:
    \begin{enumerate}
        \item\label{17.1}
        If $H$ is an $r$-Prüfer monoid, then $r=t$.
        
        \item\label{15.3}
        If $H$ is a valuation monoid, then $r=s$.
    \end{enumerate}
\end{lemma}

\medskip
Set $b_H:=r_{\textup{Zar}(G|H)}$.
We call an \(H\)-module system \emph{finitary valuative} if it is of the
form \((r_\Delta)_{\mathrm{fin}}\) for some nonempty
$\Delta\subseteq\textup{Zar}(G|H)$. The following result characterizes vacant monoids in terms of
finitary valuative $H$-module systems.

\medskip
\begin{proposition}\label{prop:vacant-valuative-closure}
The module system \(b_H\) is finitary.
If \(H\) is root closed, the following conditions are equivalent:
\begin{enumerate}
 \item \(H\) is vacant.
 \item \((r_\Delta)_{\mathrm{fin}}=b_H\) for every valuation
 representation \(\Delta\) of \(H\).
 \item \(b_H\) is the unique finitary valuative \(H\)-module system
 \(\rho\) satisfying \(\{1\}_\rho=H\).
\end{enumerate}
\end{proposition}

\begin{proof}
For a nonempty finite subset \(F\subseteq G^\bullet\) and \(x\in G^\bullet\),
\begin{equation}\label{eq:valuative-membership}
 x\in F_{r_\Delta}
 \quad\Longleftrightarrow\quad
 \Delta\subseteq\bigcup_{a\in F}U(xa^{-1}).
\end{equation}
If \(x\in A_{b_H}\setminus\{0\}\), the family
\(\{U(xa^{-1}):a\in A\setminus\{0\}\}\) covers $\textup{Zar}(G|H)$.
Quasi-compactness gives a finite subcover and therefore a finite
\(F\subseteq A\) such that \(x\in F_{b_H}\).
The zero element belongs to \(\emptyset_{b_H}\), so \(b_H\) is finitary.

Suppose \textup{(1)} holds and \(\Delta\) represents \(H\).
For every quasi-compact Zariski-open subset \(O\),
inverse density gives
\(\Delta\subseteq O\) if and only if $O=\textup{Zar}(G|H)$.
Applying this to the finite union in
\eqref{eq:valuative-membership} shows that
\(F_{r_\Delta}=F_{b_H}\) for every finite \(F\subseteq G\).
Here zero elements may be removed, and subsets of \(\{0\}\) have
closure \(\{0\}\). Finitarization proves \textup{(2)}.

Conversely, assume \textup{(2)} and suppose that a representation
\(\Delta\) is contained in a proper quasi-compact Zariski-open subset
\(O=\bigcup_{i=1}^nU(F_i)\).
Choose \(W\in\textup{Zar}(G|H)\setminus O\).
For every \(i\), choose \(u_i\in F_i\setminus W\); necessarily
\(u_i\ne0\). Then
\[
 \Delta\subseteq\bigcup_{i=1}^nU(u_i),
 \qquad W\notin\bigcup_{i=1}^nU(u_i).
 \]
For \(F=\{u_1^{-1},\ldots,u_n^{-1}\}\), this means
$1\in F_{r_\Delta}=F_{(r_\Delta)_{\mathrm{fin}}},
 \hspace{0.1cm} 1\notin F_{b_H},$
contrary to \textup{(2)}. Thus \(\Delta\) is inverse dense, proving
\textup{(1)}.

Finally, $\{1\}_{(r_\Delta)_{\mathrm{fin}}}
 =\{1\}_{r_\Delta}=\bigcap_{V\in\Delta}V$. 
 Hence the normalization in \textup{(3)} says precisely that
\(\Delta\) represents \(H\). Since \(H\) is root closed,
\(\{1\}_{b_H}=H\), and \textup{(2)} and \textup{(3)} are equivalent.
\end{proof}

\medskip
\begin{proposition}\label{proptlocal}
Every vacant monoid  is $t$-local.
\end{proposition}

\begin{proof} Set $\mathfrak m=H\setminus H^\times$.
Suppose, towards a contradiction, that $\mathfrak m_t=H$.
Since $t$ is finitary, there are nonzero
$a_1,\ldots,a_n\in\mathfrak m$ such that
$\{a_1,\ldots,a_n\}_t=H.$
We use the standard intersection formula (\cite[Theorem 11.3]{h-c98})
 $H=\bigcap_{P\in t\text{-}\textup{max}(H)}H_P.$
Every $H_P$ in this formula is root closed. 
It follows from Lemma~\ref{lem20081} that
\[
 \Delta:=
 \bigcup_{P\in t\text{-}\textup{max}(H)}\textup{Zar}(G|H_P)
\]
is a valuation representation of $H$. For each $P$, at least one $a_i$ is outside $P$.
Thus every member of \(\textup{Zar}(G|H_P)\) contains some \(a_i^{-1}\), and
\[
 \Delta\subseteq O:=\bigcup_{i=1}^nU(a_i^{-1}).
\]
By Lemma~\ref{lem:dominating}, there is a valuation
overmonoid $W$ dominating $H$.
Each $a_i$ remains a nonunit of $W$, so $W\notin O$.
Therefore $O$ is a proper inverse-closed subset containing $\Delta$,
contrary to vacancy. Thus $\mathfrak m_t=\mathfrak m$.
\end{proof}

\medskip
\begin{theorem}\label{theor1}
Let $H$ be a  monoid. Then, $H$ is vacant and $t$-Prüfer if and only if $H$ is $s$-Prüfer.
\end{theorem}
\begin{proof}
We use the standard characterization that a monoid is
$s$-Pr\"ufer if and only if it is a valuation monoid (Lemma \ref{verbvier}\eqref{sai}). Suppose first that $H$ is vacant and $t$-Prüfer.
By Proposition \ref{proptlocal}, $\mathfrak m_t=\mathfrak m$.  Since $H$ is $t$-Pr\"ufer,
$H_{\mathfrak m}$ is a valuation monoid
\cite[Theorem~9.8(1)]{h-c11}.
As $H\setminus\mathfrak m=H^\times$, we have
$H_{\mathfrak m}=H$.  Thus, $H$ is a valuation monoid.

Conversely, suppose that $H$ is $s$-Prüfer. Then, by Lemma \ref{important341}(\ref{17.1}), $H$ is a $t$-Prüfer monoid. Let $\Delta\subseteq \textup{Zar}(G|H)$ be a nonempty representation of $H$.
We show that $\Delta$ is dense in the inverse topology.
For any $x,y\in G^\bullet$, the valuation property gives
either $yx^{-1}\in H$ or $xy^{-1}\in H$.
Accordingly, either
$U(\{x\})\subseteq U(\{y\})$ or $U(\{y\})\subseteq U(\{x\}).$
Since $U(F)=\bigcap_{x\in F}U(\{x\})$, the basic open
sets $U(F)$ are linearly ordered by inclusion. Now let $\mathcal U$ be a quasi-compact Zariski-open
subset of $\textup{Zar}(G|H)$ containing $\Delta$.
It is a finite union of basic open sets, and the preceding
comparability shows that $\mathcal U=U(F)$
for some finite $F\subseteq G$.
The inclusion $\Delta\subseteq U(F)$ implies
$F\subseteq\bigcap_{V\in\Delta}V=H,$
and therefore $U(F)=\textup{Zar}(G|H)$.
Thus the only quasi-compact Zariski-open subset containing
$\Delta$ is $\textup{Zar}(G|H)$ itself.
By the definition of inverse closure,
$\overline{\Delta}^{\,\mathrm{inv}}=\textup{Zar}(G|H).$
Hence $H$ is vacant, completing the proof.
\end{proof}

\medskip
We proceed with three consequences of Theorem \ref{theor1}.

\medskip
\begin{corollary}\label{cor1}
Let $r$ be a finitary ideal system on $H$. Then $H$ is vacant and
$r$-Prüfer if and only if $H$ is a valuation monoid.
\end{corollary}

\begin{proof} Suppose that $H$ is vacant and $r$-Prüfer. By Lemma \ref{important341}(\ref{17.1}), we have $r=t$. Thus $H$ is $t$-Prüfer, so Theorem \ref{theor1} implies that $H$ is a valuation monoid.

Conversely, suppose that $H$ is a valuation monoid.
By Theorem~\ref{theor1}, $H$ is vacant.
Moreover, Lemma~\ref{important341}(\ref{15.3}) gives $r=s$.
Since every valuation monoid is $s$-Prüfer, $H$ is also $r$-Prüfer.
\end{proof}

\medskip
\begin{corollary}\label{theor2} Let $H$ be a monoid. Then, \(H\) is vacant and Krull if and only if \(H\) is $s$-Dedekind.
\end{corollary}
\begin{proof}
Suppose first that $H$ is vacant and Krull.
Then $H$ is completely integrally closed and
$v$-Noetherian. We first verify that $t=v$ on nonzero fractional ideals. Let $A\subseteq H$ contain a nonzero element.
By the ascending chain condition on integral divisorial
ideals, the family
\[
\{E_v: E\in \mathcal{P}_{\textup{fin}}(A) \textup{ with } E\neq \{0\}\}
\]
has a maximal member, say $E_v$.
For every $a\in A$, maximality gives
$E_v=(E\cup\{a\})_v.$
Thus $A\subseteq E_v$, whence $A_v=E_v$.
Consequently, $A_v=E_v\subseteq A_t\subseteq A_v.$
Clearing a common denominator extends this equality to
all nonzero fractional ideals. Since $H$ is completely integrally closed, every non-zero  fractional $v$-ideal is $v$-invertible by \cite[Theorem 14.1]{h-c98}. In particular, $H$ is $t$-Pr\"ufer.
By Theorem \ref{theor1}, the vacancy now implies that $H$ is
$s$-Pr\"ufer, and hence a valuation monoid. By Lemma \ref{important341}(\ref{15.3}), we have $t=s$. Consequently, $s=t=v$ on fractional ideals.
Thus, $H$ is $s$-Dedekind.

Conversely, suppose that $H$ is $s$-Dedekind. Using \cite[Theorem 23.3]{h-c98} for $r=s$, we see that $H$ is Krull and $s=t$. Moreover, $s$-Dedekind implies $s$-Pr\"ufer directly from the definitions. Applying Theorem \ref{theor1}, we conclude that $H$ is vacant.
\end{proof}

\medskip
The following result corresponds to the fact that a polynomial ring
over an integrally closed domain is vacant precisely when its coefficient
domain is a field; compare
\cite[Corollary~2.2.3]{FabbriThesis}.
Here $H[x]$ denotes a free monoid extension:
\[
 H[x]:=\{0\}\cup
        \{hx^n:h\in H^\bullet,\ n\in\mathbb N_0\}.
\]

\medskip
\begin{corollary}\label{prop438}
For every monoid $H$, $H[x]$  is vacant if and only if $H$ is a groupoid.
\end{corollary}

\begin{proof}
If $H^\bullet=H^\times$, membership of a nonzero element $hx^n$
of $\mathrm q(H[x])$ in $H[x]$ is determined by $n\ge0$.
Thus $H[x]$ is a valuation monoid and, therefore, by Theorem \ref{theor1} $H[x]$ is a vacant monoid.

Conversely, suppose that $a\in H^\bullet\setminus H^\times$. Both $a$ and $x$ are nonunits of $H[x]$.
Observe that $(H[x]:\{a,x\})=H[x]$.  Hence
$\{a,x\}_t=\{a,x\}_v=H[x].$
The nonunits of $H[x]$ do not form a $t$-ideal.
Proposition~\ref{proptlocal} therefore excludes vacancy.
\end{proof}

\medskip
Theorem \ref{theor1} implies that every valuation monoid is a vacant monoid. In the following example, we will provide a vacant monoid that is not a valuation monoid.

\medskip
\begin{example}\label{uududtu}
Let
$$
R=\mathbb Q[u,v]/(v^2+v-u^3+u),
$$
which is a Dedekind domain with $\operatorname{Cl}(R)\cong\mathbb Z$.
Let $H$ be the monoid of isomorphism classes of finitely generated
projective $R$-modules, with multiplication induced by direct sum
and an absorbing zero adjoined.

Choose an invertible ideal $I$ whose class generates
$\operatorname{Cl}(R)$. By
\cite[Chapter~I, Propositions~3.4 and~3.5]{weibel13},
every nonzero finitely generated projective $R$-module is
isomorphic to
$R^{n-1}\oplus I^m$
for uniquely determined $n\in\mathbb N$ and $m\in\mathbb Z$,
where negative powers denote fractional ideals.
Here $n$ is the rank and $[I]^m$ is the determinant class.
Moreover,
$$
(R^{n-1}\oplus I^m)\oplus(R^{r-1}\oplus I^s)
\cong R^{n+r-1}\oplus I^{m+s}.
$$
Thus the assignment
$$
[R^{n-1}\oplus I^m]\longmapsto x^ny^m,
$$
sending the zero module to $1$ and the adjoined absorbing zero
to $0$, induces a monoid isomorphism
$$
H\cong\{0,1\}\cup\{x^ny^m:n\in\mathbb N,\ m\in\mathbb Z\}.
$$

Identifying $H$ with this monoid, it is root closed but not a
valuation monoid, since neither $y$ nor $y^{-1}$ belongs to $H$.
Let $G$ be the quotient groupoid of $H$. Then its proper valuation overmonoids are precisely
$$
V_\pm=H\cup\{y^{\pm m}:m\in\mathbb N_0\},
\qquad
V_0=H\cup\{y^m:m\in\mathbb Z\}.
$$
Every valuation representation of $H$ contains both $V_+$ and
$V_-$, since these are the unique valuation overmonoids omitting
$y^{-1}$ and $y$, respectively. Every valuation overmonoid contains
one of them, so every Zariski-open subset containing the
representation is the whole space. Hence $H$ is vacant.
\end{example}

\medskip
\begin{example}\label{ex:vacant-puiseux}
Let $M$ be a Puiseux monoid, written multiplicatively with an
absorbing zero adjoined, and let $G$ be its quotient groupoid.
Then the following conditions are equivalent:
\begin{enumerate}
\item $M$ is root closed.
\item $M$ is a valuation monoid.
\item $M$ is vacant.
\end{enumerate}
Indeed, by \cite[Corollary~3.7]{CGG21}, $M$ is root closed
if and only if
$$
G^\bullet=M^\bullet\cup(M^\bullet)^{-1},
$$
which is precisely the valuation property. Every valuation monoid
is vacant, while every vacant monoid is root closed by definition.
Hence all three conditions are equivalent.
\end{example}

\medskip
\begin{remark}\label{remw}
The results of this section support Definition~\ref{def-vacant} as a natural notion of vacancy for monoids. As illustrated by Lemma~\ref{verbvier},
several properties of integral domains have monoid-theoretic
counterparts. Vacancy, however, need not be preserved when passing
from a domain to its multiplicative monoid. For example, let $K$ be a field, let $x$ be an indeterminate, and set
\[
D:=K[x]_{(x)}\cap K[x]_{(x-1)}\subseteq K(x).
\]
Then $D=S^{-1}K[x]$, where
\[
S:=\{f\in K[x]:f(0)\ne 0 \text{ and } f(1)\ne 0\}.
\]
Thus $D$ is a semilocal principal ideal domain with maximal ideals
$xD$ and $(x-1)D$. In particular, $D$ is a Prüfer domain and hence
a vacant domain (\cite[Remark~2.2.1]{FabbriThesis}).
By Lemma~\ref{verbvier}(\ref{fgw}), $D$ is a $t$-Prüfer monoid.
However,
\[
\frac{x}{x-1}\notin K[x]_{(x-1)}
\qquad\text{and}\qquad
\frac{x-1}{x}\notin K[x]_{(x)}.
\]
Hence neither fraction belongs to $D$, so $D$ is not a valuation
monoid. Theorem~\ref{theor1} therefore implies that $D$ is not
a vacant monoid.
\end{remark}

\bigskip
\section{The Riemann-Zariski space as $t$-spectrum of a Lorenzen $s$-monoid}\label{sec6}
\medskip
 In \cite{doniyor-carmelo1}, it was shown that both the Riemann–Zariski space $\textup{Zar}(G|H)$ and the prime $r\textup{-spectrum}$ $r\textup{-spec}(H)$  of $H$ are spectral spaces whenever $r$ is a finitary ideal system on $H$. This raises the question of whether one can construct a monoid whose prime $r$-spectrum is homeomorphic to $\textup{Zar}(G|H)$, as in the case of rings (see, \cite{fin-fon-lop13}). In this section, we answer this question.  We retain the
previously defined $H$-module system $b:=b_H$ and put
\[
\qquad C:=\{1\}_b,
 \qquad
 \mathcal F_b:=
 \{F_b:\emptyset\neq F\subseteq G^\bullet,
                  \ F\text{ finite}\}.
\]
We use the valuative description of $b$ throughout.
The construction below is the Lorenzen $s$-monoid construction;
see~\cite{HK2015} for its
algebraic background and undefined notation. Let $s=s_H$ denote the finitary $H$-module system on $G$
defined by
$$
A_s:=(A\cup\{0\})H
\qquad(A\subseteq G).
$$
Its restriction to $\mathcal P(H)$ is the $s$-ideal system
on $H$. Every overmonoid $V$ of $H$ satisfies
$V_s=VH=V$, so the $s$-valuation monoids in $G$ are
precisely the members of $\textup{Zar}(G|H)$. 
The valuative description of $b$ and
\cite[Theorem~4.4(3)]{HK2015}  give $b=s_a$,
where $s_a$ is the cancellative closure of $s$ in
Halter-Koch's notation.

\medskip
\begin{lemma}\label{lem:rz-finite-modules}
For every nonempty finite subset $F\subseteq G^\bullet$ and
every $V\in\textup{Zar}(G|H)$, one has
\begin{equation}\label{eq:rz-extension}
 F_bV=FV.
\end{equation}
Moreover, $\mathcal F_b$ is a commutative cancellative monoid
with identity $C$ under the multiplication $I*J:=(IJ)_b$.
For nonempty finite subsets $F,E\subseteq G^\bullet$,
\begin{equation}\label{eq:rz-products}
 (F_bE_b)_b=(FE)_b,
 \qquad
 (F_b\cup E_b)_b=(F\cup E)_b.
\end{equation}
\end{lemma}

\begin{proof}
The valuative description of $b$ gives $F\subseteq F_b\subseteq FV$
for every $V\in\textup{Zar}(G|H)$. Since $V^2=V$, this gives
\eqref{eq:rz-extension}.

By \cite[Theorem~2.4]{HK2015}, $b=s_a$ is cancellative.
Thus Theorem~2.3(c) of the same paper gives the cancellative
monoid of finitely generated $b$-modules under $*$, with identity
$C=\{1\}_b$. Its nonzero part is $\mathcal F_b$.
The product identity in \eqref{eq:rz-products} is the
$b$-product formula in \cite[Section~2, item~3]{HK2015}.
The union identity follows from
$F\cup E\subseteq F_b\cup E_b\subseteq(F\cup E)_b$.
\end{proof}

Let $L$ be the group of fractions of $\mathcal F_b$, and write
its elements as formal fractions $I/J$. Define
\begin{equation}\label{eq:rz-monoid}
 \Lambda_s^+(H):=\{0\}\cup\{I/J\in L:I\subseteq J\},
\end{equation}
where $0$ is an adjoined absorbing element. The identity
is $C/C$, denoted by $1$. With $b=s_a$, these are the Lorenzen
$s$-monoid $\Lambda_s^+(H)$ and its quotient groupoid
$\Lambda_s(H)=L\cup\{0\}$ from \cite[Section~4]{HK2015}.

For $V\in\textup{Zar}(G|H)$, write the totally ordered group
$\Gamma_V:=G^\bullet/V^\times$ additively, and let
$v_V:G^\bullet\longrightarrow\Gamma_V$ be the quotient map,
with the order chosen so that
$$
 v_V(g)\geq 0\quad\Longleftrightarrow\quad g\in V.
$$

\medskip
\begin{lemma}\label{lem:rz-lorenzen-monoid}
For every $V\in\textup{Zar}(G|H)$, the formula
\begin{equation}\label{eq:rz-values}
 \lambda_V(F_b/E_b):=
 \min_{f\in F}v_V(f)-\min_{e\in E}v_V(e)
\end{equation}
defines a group homomorphism $\lambda_V:L\longrightarrow\Gamma_V$.
The group $L$ is lattice-ordered, with positive cone
$\bigl(\Lambda_s^+(H)\bigr)^\bullet$, and each $\lambda_V$
preserves meets. For $I,J,I',J'\in\mathcal F_b$,
\begin{equation}\label{eq:rz-meet}
 \frac{I}{J}\wedge\frac{I'}{J'}
   =\frac{(IJ'\cup I'J)_b}{(JJ')_b}.
\end{equation}
Consequently, $\Lambda_s^+(H)$ is a reduced cancellative
GCD-monoid whose quotient groupoid is $L\cup\{0\}$. Furthermore, the map
$$
 \tau:G^\bullet\longrightarrow L,
 \qquad \tau(g):=\{g\}_b/C,
$$
is a group homomorphism,
$\tau(H^\bullet)\subseteq\bigl(\Lambda_s^+(H)\bigr)^\bullet$,
and every element of $L$ has the form
\begin{equation}\label{eq:rz-normal-form}
 \frac{F_b}{E_b}
   =\frac{\bigwedge_{f\in F}\tau(f)}
          {\bigwedge_{e\in E}\tau(e)}.
\end{equation}
\end{lemma}

\begin{proof}
By \cite[Theorem~4.2(1)--(3)]{HK2015}, $\Lambda_s^+(H)$ is
a reduced GCD-monoid, and $I/J\in\Lambda_s^+(H)$ if and
only if $I\subseteq J$. Its quotient groupoid is $L\cup\{0\}$
by \cite[Section~4]{HK2015}. The divisibility order extends
to $L$ with positive cone $\bigl(\Lambda_s^+(H)\bigr)^\bullet$.
Meets in $L$ are obtained by multiplying by a common denominator
in $\bigl(\Lambda_s^+(H)\bigr)^\bullet$, taking a gcd in
$\Lambda_s^+(H)$, and dividing by that denominator. Inversion
then gives joins.

For the explicit meet, set $K=(IJ'\cup I'J\cup JJ')_b$.
Multiplication by $(JJ')_b/K$ sends $I/J$ and $I'/J'$ to
$(IJ')_b/K$ and $(I'J)_b/K$, respectively, both in
$\bigl(\Lambda_s^+(H)\bigr)^\bullet$.
The common-denominator gcd formula of
\cite[Theorem~4.2(3)]{HK2015} gives their gcd as
$(IJ'\cup I'J)_b/K$. Dividing by $(JJ')_b/K$ gives
\eqref{eq:rz-meet}.

The map $\tau$ is the restriction of the Lorenzen
$s$-homomorphism in \cite[Section~4]{HK2015}.
For $h\in H^\bullet$, one has $\{h\}_b=hC\subseteq C$,
so $\tau(h)\in\bigl(\Lambda_s^+(H)\bigr)^\bullet$.
Repeated application of \eqref{eq:rz-meet} gives
$F_b/C=\bigwedge_{f\in F}\tau(f)$, which proves
\eqref{eq:rz-normal-form}.

Let $t=t_{\Lambda_s^+(H)}$ be the usual $t$-system of
$\Lambda_s^+(H)$. As in the proof of
\cite[Theorem~4.4(2)]{HK2015}, Theorem~4.3 of that paper
extends the residue map $G\to G/V^\times$ to a
$(t,t_{V/V^\times})$-homomorphism
$\phi_V:L\cup\{0\}\to G/V^\times$ along $\tau$, where
$t_{V/V^\times}$ is the usual $t$-system of $V/V^\times$.
By \cite[Theorem~3.5]{HK2015}, the restriction of $\phi_V$
to $\Lambda_s^+(H)$ preserves gcds. After passage to quotient
groups, it preserves meets by clearing denominators.
On nonzero elements, identify $G/V^\times$ with the additive
ordered group $\Gamma_V$. Since $\phi_V\circ\tau$ is the
residue map, applying $\phi_V$ to \eqref{eq:rz-normal-form}
gives \eqref{eq:rz-values}.
\end{proof}

\medskip
\begin{lemma}\label{lem:rz-prime-correspondence}
For every $V\in\textup{Zar}(G|H)$, the set
\begin{equation}\label{eq:rz-prime}
 P_V:=\{0\}\cup
 \{m\in\bigl(\Lambda_s^+(H)\bigr)^\bullet:\lambda_V(m)>0\}
\end{equation}
is a proper prime $t$-ideal of $\Lambda_s^+(H)$. The map
$$
 \Theta:\textup{Zar}(G|H)
 \longrightarrow t\textup{-spec}\bigl(\Lambda_s^+(H)\bigr),
 \qquad V\longmapsto P_V,
$$
is bijective.
\end{lemma}

\begin{proof}
By \cite[Theorem~3.7(1)]{HK2015}, the $t$-valuation monoids
of $\Lambda_s^+(H)$ are precisely the localizations
$\bigl(\Lambda_s^+(H)\bigr)_P$ at prime $t$-ideals $P$.
The map $P\mapsto\bigl(\Lambda_s^+(H)\bigr)_P$ is bijective,
with inverse $W\mapsto(W\setminus W^\times)\cap\Lambda_s^+(H)$.
By \cite[Theorem~4.4(2)]{HK2015}, pullback along $\tau$,
extended by $\tau(0)=0$, gives a bijection from these
$t$-valuation monoids to $\textup{Zar}(G|H)$.

In the proof of \cite[Theorem~4.4(2)]{HK2015}, the $t$-valuation monoid
corresponding to $V$ is $\phi_V^{-1}(V/V^\times)$.
With $\phi_V$ as in the proof of
Lemma~\ref{lem:rz-lorenzen-monoid}, this is
$$
 W_V=\{0\}\cup\{z\in L:\lambda_V(z)\geq 0\}.
$$
Since $W_V^\times=\{z\in L:\lambda_V(z)=0\}$, we have
$(W_V\setminus W_V^\times)\cap\Lambda_s^+(H)=P_V$.
Thus $\Theta$ is the inverse of
$P\mapsto\tau^{-1}\bigl((\Lambda_s^+(H))_P\bigr)$.

For $g\in G^\bullet$, define
\begin{equation}\label{eq:rz-epsilon}
 \epsilon_g:=\frac{C}{\{1,g\}_b}
             =(1\wedge\tau(g))^{-1}
             \in\bigl(\Lambda_s^+(H)\bigr)^\bullet.
\end{equation}
Equation~\eqref{eq:rz-values} yields
$\lambda_V(\epsilon_g)=-\min\{0,v_V(g)\}$.
Consequently, $g\in V$ if and only if $\epsilon_g\notin P_V$.
\end{proof}

\medskip
\begin{proposition}\label{propsgd}
Let $F,E$ be nonempty finite subsets of $G^\bullet$ such that
$m:=F_b/E_b\in\bigl(\Lambda_s^+(H)\bigr)^\bullet$. Then
\begin{equation}\label{eq:rz-open-pullback}
 \Theta^{-1}(\mathbf D_t(m))
   =\bigcap_{e\in E}\bigcup_{f\in F}U(e/f).
\end{equation}
Moreover,  for $g\in G^\bullet$,
\begin{equation}\label{eq:rz-inverse-pullback}
 \Theta^{-1}(\mathbf D_t(\epsilon_g))=U(g).
\end{equation}
\end{proposition}

\begin{proof}
For every $V\in\textup{Zar}(G|H)$, nonnegativity of
$\lambda_V(m)$ gives
\begin{align*}
 V\in\Theta^{-1}(D_t(m))
 &\Longleftrightarrow \lambda_V(m)=0\\
 &\Longleftrightarrow EV\subseteq FV\\
 &\Longleftrightarrow
   \text{for every }e\in E\text{ there exists }f\in F
                         \text{ such that }e/f\in V.
\end{align*}
This proves~\eqref{eq:rz-open-pullback}.
Equation~\eqref{eq:rz-inverse-pullback} follows from
$g\in V\Longleftrightarrow\epsilon_g\notin P_V$, proved
in Lemma~\ref{lem:rz-prime-correspondence}.
\end{proof}

\medskip
\begin{theorem}\label{main1}
Let $H$ be a  monoid with quotient
groupoid $G$.  The map
$$
 \Theta:\textup{Zar}(G|H)
 \longrightarrow t\textup{-spec}\bigl(\Lambda_s^+(H)\bigr),
 \qquad V\longmapsto P_V,
$$
where $P_V$ is defined in~\eqref{eq:rz-prime}, is a
homeomorphism when both spaces are endowed with their
Zariski topologies.
\end{theorem}

\begin{proof}
 By Lemma~\ref{lem:rz-prime-correspondence},
$\Theta$ is bijective. By Proposition~\ref{propsgd},
equation~\eqref{eq:rz-open-pullback} expresses the inverse
image of every principal open $\mathbf D_t(m)$, for $m\neq0$, as a
finite intersection of finite unions of open sets in
$\textup{Zar}(G|H)$. The inverse image of $\mathbf D_t(0)$ is empty.
Thus $\Theta$ is continuous. Finally,
\eqref{eq:rz-inverse-pullback} and bijectivity give
$\Theta(U(g))=\mathbf D_t(\epsilon_g)$ for every $g\in G^\bullet$.
Since the sets $U(g)$ form a subbasis and
$U(0)=\textup{Zar}(G|H)$, the inverse of $\Theta$ is
continuous as well.
\end{proof}

\providecommand{\bysame}{\leavevmode\hbox to3em{\hrulefill}\thinspace}
\providecommand{\MR}{\relax\ifhmode\unskip\space\fi MR }
% \MRhref is called by the amsart/book/proc definition of \MR.
\providecommand{\MRhref}[2]{%
  \href{http://www.ams.org/mathscinet-getitem?mr=#1}{#2}
}

%\bibliography{C:/Users/geroldin/Dropbox/factorization-theory/ger,C:/Users/geroldin/Dropbox/factorization-theory/hk,C:/Users/geroldin/Dropbox/factorization-theory/fact,C:/Users/geroldin/Dropbox/factorization-theory/zerosum,C:/Users/geroldin/Dropbox/factorization-theory/ideal}
%\bibliographystyle{amsplain}

%\bibliographystyle{ieeetr}
%\bibliography{ref}

\end{document}